\documentclass[12pt,a4paper]{article}
\usepackage[T1]{fontenc}
\usepackage{lmodern}
\usepackage[margin=27mm]{geometry}
\usepackage{amsmath,amssymb,amsthm}
\usepackage{microtype}
\usepackage[noadjust]{cite}
\usepackage[hidelinks]{hyperref}
\hypersetup{
  pdftitle={Matching extendability and factor-criticality of primitive strongly regular graphs},
  pdfauthor={Qiuli Li and Wang Zhao}
}
\newtheorem{theorem}{Theorem}[section]
\newtheorem{lemma}[theorem]{Lemma}

\newtheorem{conjecture}[theorem]{Conjecture}
\newtheorem*{quotedtheorem}{Theorem}
\theoremstyle{remark}
\newtheorem{remark}[theorem]{Remark}
\numberwithin{equation}{section}
\DeclareMathOperator{\ext}{ext}
\title{Matching extendability and factor-criticality\\
of primitive strongly regular graphs}
\author{Qiuli Li\thanks{Corresponding author.}\enspace and Wang Zhao\\[5pt]
\small School of Mathematics and Statistics, Lanzhou University\\
\small Lanzhou, Gansu 730000, P. R. China\\[3pt]
\small E-mail addresses: \href{mailto:qlli@lzu.edu.cn}{qlli@lzu.edu.cn} (Q. Li),
\href{mailto:1915864356@qq.com}{1915864356@qq.com} (W. Zhao)}
\date{}

\begin{document}
\maketitle

\begin{abstract}
Cioab\u{a} and Li [\emph{Electron. J. Combin.} \textbf{21} (2014),
no.~2, \#P2.34] proved that a primitive strongly regular graph of
even order with parameters $(v,k,\lambda,\mu)$, where $k\ge3$ and
$\lambda\ge1$, has extendability at least $\lfloor k/3\rfloor$ if
$\mu\le k/2$ and at least $\lceil(k+1)/4\rceil$ if $\mu>k/2$.
They also showed that a primitive triangular graph of degree $k$
has extendability $k/2-1$ if its order is even and
near-extendability $k/2-1$ if its order is odd. They conjectured that
every primitive strongly regular graph of degree $k$ is
$(\lceil k/2\rceil-1)$-extendable
if its order is even and $(\lceil k/2\rceil-1)$-near-extendable if
its order is odd. We give an independent proof of this conjecture
by establishing a stronger factor-criticality result. Every primitive
strongly regular graph of degree $k$ is $(k-2)$-factor-critical if
its order and degree are both even, and $(k-1)$-factor-critical if
they have opposite parity.
\end{abstract}



\section{Introduction}\label{sec:intro}

All graphs in this paper are finite and simple. We follow the terminology
of Diestel~\cite{Diestel}. A \emph{matching} of a graph $G$ is
a set of independent edges of $G$. It is
\emph{perfect} if every vertex of $G$ is incident with an edge of
the matching.
Let $t$ be a nonnegative integer. A connected graph $G$ of even order
at least $2t+2$ is \emph{$t$-extendable} if it has a perfect matching
and every matching of size $t$ in $G$
extends to a perfect matching of $G$.
Plummer~\cite{Plummer} introduced $t$-extendability
and proved that every $t$-extendable graph is $j$-extendable for
$0\le j\le t$. If $G$ is $t$-extendable for some $t$, the largest such $t$ is
its \emph{matching extendability}, denoted by $\ext(G)$. For further background on
matching extendability, see~\cite{PlummerSurvey,PlummerProgress,LP,YL}.

A $k$-regular graph of order $v$ with $0<k<v-1$ is called
\emph{strongly regular} with parameters $(v,k,\lambda,\mu)$ if
each pair of adjacent vertices has exactly $\lambda$ common neighbors
and each pair of distinct nonadjacent vertices has exactly $\mu$
common neighbors.

Holton and Lou proved the following result on
$1$-extendability.

\begin{theorem}[{\cite{HL}}]
Every connected strongly regular graph of even order is $1$-extendable.
\end{theorem}

Following Brouwer and Haemers~\cite{BH}, we
call a strongly regular graph $G$ \emph{primitive} if both $G$ and
its complement are connected, and \emph{imprimitive} otherwise.
Every connected imprimitive strongly regular graph is a
complete multipartite graph with parts of equal size~\cite{BH,BvM}.
Cioab\u{a} and Li~\cite{CL} determined the matching extendability of
these graphs in even order. Attention therefore turns to the primitive case.

Holton and Lou~\cite{HL} proved that a primitive strongly regular
graph of even order and degree $k\ge4$ is $2$-extendable if
$\mu\ge k/3$. Lou and Zhu obtained the following result.

\begin{theorem}[{\cite{LZ}}]
Let $G$ be a primitive strongly regular graph of even order and degree
at least three. Then $\ext(G)\ge2$ unless $G$ is the Petersen graph,
for which $\ext(G)=1$.
\end{theorem}

Cioab\u{a} and Li characterized the $3$-extendable primitive strongly
regular graphs of even order. A $3$-extendable graph has minimum
degree at least four~\cite{Plummer}. The only primitive strongly
regular graph of degree four is the Paley graph on nine vertices
~\cite{CL}. Hence $3$-extendability in a primitive strongly
regular graph of even order requires $k\ge5$. Cioab\u{a} and Li also
obtained lower bounds on matching extendability in terms of $k$ and
$\mu$.

\begin{theorem}[{\cite{CL}}]
Let $G$ be a primitive strongly regular graph with parameters
$(v,k,\lambda,\mu)$, where $v$ is even.
\begin{enumerate}
\item[\textup{(i)}] The graph $G$ is $3$-extendable if and only if
$k\ge5$ and $G$ is neither the complement of the Petersen graph nor
the Shrikhande graph. Both exceptional graphs have matching
extendability $2$.

\item[\textup{(ii)}] If $k\ge3$ and $\lambda\ge1$, then
\[
\ext(G)\ge
\begin{cases}
\lfloor k/3\rfloor,  & \mu\le k/2,\\[2pt]
\lceil(k+1)/4\rceil, & \mu>k/2.
\end{cases}
\]
\end{enumerate}
\end{theorem}

The preceding results concern graphs of even order. For graphs of odd
order, we consider extensions to \emph{near-perfect matchings}, which
cover all but one vertex. The vertex to be left uncovered is prescribed.
For $S\subseteq V(G)$, write $G-S$ for the subgraph induced by
$V(G)\setminus S$. For a single vertex $x$, write $G-x$ for
$G-\{x\}$.
Let $t$ be a nonnegative integer. A graph $G$ of odd order at least
$2t+3$ is \emph{$t$-near-extendable} if it has a near-perfect matching
and, for every vertex $x$ of $G$, every matching of size $t$ in $G-x$
extends to a perfect matching of $G-x$. If $G$ is $t$-near-extendable
for some $t$, the largest such $t$ is the \emph{near-extendability}
of $G$.

For a connected imprimitive strongly regular graph $G$ of odd order,
write $m$ for the number of parts and $a$ for their common size.
The near-extendability of $G$ is $(a(m-2)-1)/2$~\cite{CL}.
For primitive strongly regular graphs of odd order, Cioab\u{a}
and Li stated the following result.

\begin{quotedtheorem}[{\cite{CL}}]
Every primitive strongly regular graph of odd order and degree at least
three is $1$-near-extendable. Among these graphs, the Paley graph on
nine vertices is the only exception to $2$-near-extendability.
\end{quotedtheorem}

The \emph{triangular graph} $T(n)$ is the line graph of the complete
graph $K_n$. Its vertices are the edges of $K_n$, and two vertices
are adjacent when the corresponding edges share an endpoint.
Each edge of $K_n$ meets $2(n-2)$ other edges. Two incident edges are
met by $n-3$ other edges at their common endpoint and by the edge
joining their other endpoints. Two disjoint edges are met by the
four edges joining an endpoint of one to an endpoint of the other.
Thus, for $n\ge5$, the graph $T(n)$ is strongly regular with parameters
\[
  (v,k,\lambda,\mu)
  =\left(\binom{n}{2},\,2(n-2),\,n-2,\,4\right).
\]
Since $0<\mu=4<2(n-2)=k$ for $n\ge5$, the graph $T(n)$ is
primitive~\cite{BvM}.

\begin{theorem}[{\cite{CL}}]\label{thm:triangular-extendability}
Let $n\ge5$. If $T(n)$ has even order, then $\ext(T(n))=n-3$.
If $T(n)$ has odd order, then its near-extendability is $n-3$.
\end{theorem}

Since $k=2(n-2)$, the value $n-3$
for $T(n)$ equals $\lceil k/2\rceil-1$. Cioab\u{a} and Li proposed
the following lower bound for all primitive strongly regular graphs.

\begin{conjecture}[{\cite{CL}}]\label{conj:CL}
Let $G$ be a primitive strongly regular graph of degree $k$.
If $G$ has even order, then $\ext(G)\ge\lceil k/2\rceil-1$.
If $G$ has odd order, then $G$ is
$(\lceil k/2\rceil-1)$-near-extendable.
\end{conjecture}

We prove that deleting any set of fewer than $k$ vertices from a
primitive strongly regular graph of degree $k$ leaves a graph with a
perfect matching whenever the remaining order is even.
This deletion property implies Conjecture~\ref{conj:CL}.

An earlier version of this manuscript containing the vertex-deletion
theorem was submitted on December~4, 2026. Subsequently,
Romaniello~\cite{Romaniello} posted a preprint that also proves
Conjecture~\ref{conj:CL}. Corollary~3.1 of that preprint includes our
vertex-deletion result and identifies the exceptional deletions when
$|D|=k$ and the remaining order is even.

Let $G$ be a graph of order $v$. For an integer $p$ with $0\le p\le v$
and $p\equiv v\pmod{2}$, the graph $G$ is \emph{$p$-factor-critical}
if $G-S$ has a perfect matching for every $S\subseteq V(G)$ with
$|S|=p$.

\begin{theorem}\label{thm:vertex-deletion}
A primitive strongly regular graph $G$ of order $v$ and degree $k$
is $(k-2)$-factor-critical if $v$ and $k$ are both even, and
$(k-1)$-factor-critical if they have opposite parity.
Consequently, $\ext(G)\ge\lceil k/2\rceil-1$ if $v$
is even, and $G$ is $(\lceil k/2\rceil-1)$-near-extendable if $v$
is odd.
\end{theorem}

\begin{remark}[Sharpness of Theorem~\ref{thm:vertex-deletion}]
Theorem~\ref{thm:vertex-deletion} gives,
for each graph $G$ under consideration, the largest integer $p<v$
for which $G$ is $p$-factor-critical. Indeed, if $G$ is
$p$-factor-critical with $1\le p<v$, then it is
$(p+1)$-edge-connected~\cite{Favaron}. Thus the minimum degree of $G$ is at least $p+1$. Since $G$
is $k$-regular, we have $p\le k-1$.
The largest integer at most $k-1$ with the same parity as $v$ is
$k-2$ when $v$ and $k$ are both even, and $k-1$ when they have
opposite parity.

The matching extendability bound for even
order and the near-extendability bound for odd order are both best
possible. The triangular graph $T(n)$ has degree $k=2(n-2)$, so the
exact value $n-3$ in Theorem~\ref{thm:triangular-extendability} equals
$\lceil k/2\rceil-1$. The order $\binom{n}{2}$ is even for
$n\equiv0,1\pmod4$ and odd for $n\equiv2,3\pmod4$. Thus infinitely
many triangular graphs attain each bound.
\end{remark}

We prove Theorem~\ref{thm:vertex-deletion} by contradiction.
Suppose that $D\subseteq V(G)$, $|D|<k$, and $G-D$ has even
order and no perfect matching. A strengthened form of Tutte's
theorem gives a set $X\subseteq V(G-D)$ such that $G-(D\cup X)$ has at least
$|X|+2$ odd components. Thus $S=D\cup X$ is a \emph{vertex cut},
a vertex set whose deletion leaves at least two components.
For this cut, we use adjacency eigenvalue bounds and edge counting
to show that $G-S$ has at most $|S|-k+2$ components. Since
$|S|=|D|+|X|$ and $|D|<k$, this upper bound is at most $|X|+1$,
which contradicts the lower bound.

\section{Preliminaries}\label{sec:prelim}

For a graph $G$, let $c(G)$ denote its number of components.
We use the following strengthened form of Tutte's theorem.

\begin{theorem}[{\cite{Diestel}}]\label{thm:strong-tutte}
Every graph $G$ has a set $X\subseteq V(G)$ such that
each component of $G-X$ is $1$-factor-critical and there is a matching
between $X$ and $V(G)\setminus X$ that covers every vertex of $X$ and
at most one vertex of each component of $G-X$.
For every such set $X$, $G$ has a perfect matching if and only if
$c(G-X)=|X|$.
\end{theorem}

For a graph $G$ of order $v\ge1$, write its adjacency eigenvalues as
$\theta_1(G)\ge\cdots\ge\theta_v(G)$, counted with multiplicity.

\begin{lemma}[{\cite{BH}}]\label{lem:interlacing}
Let $G$ be a graph with at least one vertex.
\begin{enumerate}
\item[\textup{(i)}] The average degree of $G$ is at most $\theta_1(G)$.
\item[\textup{(ii)}] If $G'$ is an induced subgraph of $G$ of
order at least two, then $\theta_2(G')\le\theta_2(G)$.
\item[\textup{(iii)}] If $G_1$ and $G_2$ are nonempty
vertex-disjoint induced subgraphs of $G$ with no edges between them,
then $\min\{\theta_1(G_1),\theta_1(G_2)\}\le\theta_2(G)$.
\end{enumerate}
\end{lemma}

The first two parts of the following lemma are from Brouwer and
Haemers, and the last is from Brouwer and Van Maldeghem.

\begin{lemma}[{\cite{BH,BvM}}]\label{lem:srg-facts}
Let $G$ be a primitive strongly regular graph with parameters
$(v,k,\lambda,\mu)$.
\begin{enumerate}
\item[\textup{(i)}] We have $0<\mu<k$, and $G$ has diameter two.
For every vertex $x$, the vertices at distance two from $x$ induce a
connected subgraph.
\item[\textup{(ii)}] The three distinct adjacency eigenvalues of $G$
are $k$, $\theta_2(G)$ and $\theta_v(G)$, and
$\theta_2(G)\theta_v(G)=\mu-k$.
\item[\textup{(iii)}] If $G$ is not isomorphic to the $5$-cycle $C_5$,
then $\theta_v(G)\le -2$.
\end{enumerate}
\end{lemma}

\begin{lemma}\label{lem:second-spectral}
Let $G$ be a primitive strongly regular graph with parameters
$(v,k,\lambda,\mu)$. For $x\in V(G)$, let $J$ be the subgraph induced
by the vertices at distance two from $x$. Then $J$ is connected and
$(k-\mu)$-regular, with $k-\mu>0$, and
\[
  \theta_2(J)\le \frac{k-\mu}{2}.
\]
\end{lemma}

\begin{proof}
For $z\in V(G)$, write $N(z)$ for the neighborhood of $z$ in $G$.
By Lemma~\ref{lem:srg-facts}\textup{(i)}, $J$ is connected and $G$
has diameter two. Thus every vertex other than $x$ is either adjacent
to $x$ or at distance two from $x$. The three sets $\{x\}$, $N(x)$
and $V(J)$ therefore form a partition of $V(G)$. Since $k<v-1$ by
definition, we have $|V(J)|=v-k-1>0$.

Fix $y\in V(J)$. Since $x$ and $y$ are nonadjacent, their
common neighbors are exactly the $\mu$ vertices of $N(y)\cap N(x)$.
The remaining $k-\mu$ neighbors of $y$ are outside both $\{x\}$ and
$N(x)$, so the partition places them all in $V(J)$. Since $J$ is
induced, these are precisely the neighbors of $y$ in $J$.
This proves that $J$ is $(k-\mu)$-regular. Moreover, $k-\mu>0$ by
Lemma~\ref{lem:srg-facts}\textup{(i)}, so $J$ has at least two
vertices and $\theta_2(J)$ is defined.

If $G\cong C_5$, the two vertices at distance two from $x$ are
adjacent, so $J\cong K_2$. In this case $k=2$, $\mu=1$ and
$\theta_2(J)=-1\le \frac{k-\mu}{2}$.

Suppose now that $G\not\cong C_5$. By
Lemma~\ref{lem:srg-facts}\textup{(ii)}, we have
$\theta_2(G)\theta_v(G)=\mu-k$, and part~\textup{(iii)} gives
$-\theta_v(G)\ge2$. Since $J$ is an induced subgraph of $G$,
Lemma~\ref{lem:interlacing}\textup{(ii)} yields
\[
  \theta_2(J)\le \theta_2(G)
  =\frac{k-\mu}{-\theta_v(G)}
  \le \frac{k-\mu}{2}. \qedhere
\]
\end{proof}

We also use the following theorem of Brouwer and Mesner.

\begin{theorem}[{\cite{BM}}]\label{thm:connectivity}
Let $G$ be a connected strongly regular graph of degree $k$. Every
vertex cut of $G$ has size at least $k$, and every vertex cut of
size $k$ is the neighborhood of a vertex.
\end{theorem}

\section{Proof of the main result}\label{sec:proof}

\begin{proof}[Proof of Theorem~\ref{thm:vertex-deletion}]
Let $G$ be a primitive strongly regular graph with
parameters $(v,k,\lambda,\mu)$.
Let $D\subseteq V(G)$ be such that $|D|<k$ and $G-D$ has even
order. It suffices to show that $G-D$ has a perfect matching.
Suppose, to the contrary, that no such matching exists.
Apply Theorem~\ref{thm:strong-tutte} to $G-D$ and choose
$X\subseteq V(G-D)$ as in the theorem. Let $q=c\bigl((G-D)-X\bigr)$.
There is a matching in $G-D$ that joins each vertex of $X$ to a
different one of these components, so $q\ge |X|$. Equality would
give a perfect matching of $G-D$ by the last assertion of the
theorem, so $q>|X|$.

By Theorem~\ref{thm:strong-tutte}, each component of $(G-D)-X$
is $1$-factor-critical. Deleting any one vertex from such a component
leaves a graph with a perfect matching and hence even order.
Thus each component has odd order. The vertex sets of these $q$ components, together with $X$,
form a partition of $V(G-D)$. Since $G-D$ has even order, we have
\[
  |X|+q\equiv |V(G-D)|\equiv 0\pmod{2}.
\]
Thus $q$ and $|X|$ have the same parity, and $q>|X|$ gives
$q\ge |X|+2$.

Now set $S=D\cup X$. Since $G-S=(G-D)-X$ has at least two components,
$S$ is a vertex cut of $G$. As $D$ and $X$ are disjoint and
$|D|\le k-1$, we obtain
\begin{equation}\label{eq:tutte-cut}
  c(G-S)=q\ge |X|+2=|S|-|D|+2\ge |S|-k+3.
\end{equation}

To contradict \eqref{eq:tutte-cut}, we now show
that $q\le |S|-k+2$.
By Theorem~\ref{thm:connectivity}, $|S|\ge k$. Suppose first that
$|S|=k$. Then $S=N(u)$ for some vertex $u$ by the same theorem.
Thus $u$ is isolated in $G-S$. Since $G$ has diameter two, the
vertices of $G-S$ other than $u$ are precisely those at distance
two from $u$. There are $v-k-1>0$ such vertices, and they induce
a connected subgraph by Lemma~\ref{lem:second-spectral}. Hence
$G-S$ has exactly two components, and $q=2=|S|-k+2$.
This contradicts \eqref{eq:tutte-cut}.

Hence $|S|\ge k+1$. By \eqref{eq:tutte-cut},
we have $q\ge4$.

Choose a component of $G-S$ of minimum order $m$ and a vertex $x$
in it. Let $J$ be the subgraph of $G$ induced by the vertices at
distance two from $x$. At most $m-1$ neighbors of $x$ lie in its
component. Every neighbor of $x$ outside $S$ lies in this component,
so $|S\cap N(x)|\ge k-(m-1)=k-m+1$. Since $x\notin S$ and $G$ has
diameter two, $S\cap V(J)=S\setminus N(x)$. Hence
\begin{equation}\label{eq:smallest-cut}
  |S\cap V(J)|=|S|-|S\cap N(x)|\le |S|-k+m-1.
\end{equation}

The other $q-1$ components of $G-S$ are induced subgraphs of $J$,
since none of their vertices is adjacent to $x$ and $G$ has diameter
two. Among them, choose a component $C_0$ for which $\theta_1(C_0)$
is as large as possible. For each of the other $q-2$ components $C$,
we have $\theta_1(C)\le\theta_1(C_0)$.
As $C$ and $C_0$ are distinct components of $G-S$, no edge
of $J$ joins them. Hence Lemma~\ref{lem:interlacing}\textup{(iii)},
applied to $C$ and $C_0$ in $J$, gives $\theta_1(C)\le\theta_2(J)$.
By Lemma~\ref{lem:second-spectral}, $J$ is $(k-\mu)$-regular and
$\theta_2(J)\le (k-\mu)/2$. Thus each such component $C$ has
average degree at most $(k-\mu)/2$ by
Lemma~\ref{lem:interlacing}\textup{(i)}, so
\begin{equation}\label{eq:component-internal-edges}
  2|E(C)|\le \frac{k-\mu}{2}|V(C)|.
\end{equation}

For each of these $q-1$ components $C$, every edge of $J$ with
exactly one endpoint in $V(C)$ joins $V(C)$ to $S\cap V(J)$,
since both endpoints of an edge of $G-S$ lie in the same component.
For each of the $q-2$ components $C$ distinct from $C_0$, we
count the edges of $J$ between $V(C)$ and $S\cap V(J)$.
Since $J$ is $(k-\mu)$-regular, the sum of the degrees in $J$ of
the vertices of $C$ is $(k-\mu)|V(C)|$. In this sum, each edge of
$C$ is counted twice and each edge between $V(C)$ and
$S\cap V(J)$ is counted once. Thus the number of edges of $J$
from $C$ to $S\cap V(J)$ is $(k-\mu)|V(C)|-2|E(C)|$. By \eqref{eq:component-internal-edges},
we obtain
\begin{equation}\label{eq:component-edges}
  (k-\mu)|V(C)|-2|E(C)|
  \ge (k-\mu)|V(C)|-\frac{k-\mu}{2}|V(C)|
  = \frac{k-\mu}{2}|V(C)|.
\end{equation}
In particular, each of these $q-2$ components is joined to
$S\cap V(J)$ by at least $k-\mu$ edges of $J$. If $|V(C)|\ge2$,
this follows from \eqref{eq:component-edges}. If $|V(C)|=1$,
the $k-\mu$ edges incident with its only vertex in $J$ all join
it to $S\cap V(J)$.

Consider the edges of $J$ between $S\cap V(J)$
and the union of the $q-1$ components of $G-S$ not containing $x$.
To obtain a lower bound, we count these edges at their endpoints
in the $q-1$ components.
Since $q\ge4$, choose two of the $q-2$ components distinct from
$C_0$. Both have order at least $m$. By \eqref{eq:component-edges},
each is joined to $S\cap V(J)$ by at least $(k-\mu)m/2$
edges of $J$, giving at least $(k-\mu)m$ such edges in total.
Among these $q-1$ components, the $q-4$ other than $C_0$ and
the two just chosen are each joined to $S\cap V(J)$ by at least
$k-\mu$ edges of $J$. Since $J$ is connected and contains vertices
outside $V(C_0)$, at least one edge of $J$ has exactly one endpoint
in $V(C_0)$ and hence joins $V(C_0)$ to $S\cap V(J)$.
Each counted edge has exactly one endpoint in the union of the
$q-1$ components, so the contributions from the components can be added.
Thus the number of edges of $J$ between $S\cap V(J)$ and the union
of these $q-1$ components is at least $(k-\mu)m+(q-4)(k-\mu)+1$.

To obtain an upper bound on the number of edges of $J$ between
$S\cap V(J)$ and the union of these $q-1$ components, we count these
edges at their endpoints in $S\cap V(J)$. By
Lemma~\ref{lem:second-spectral}, each vertex in $S\cap V(J)$ has
degree $k-\mu$ in $J$ and is therefore incident with at most $k-\mu$
of these edges. Since each of these edges has exactly one endpoint
in $S\cap V(J)$, their number is at most $(k-\mu)|S\cap V(J)|$.
Combining the lower and upper bounds for the number of these edges gives
\[
  (k-\mu)|S\cap V(J)|\ge (k-\mu)(m+q-4)+1.
\]
Since $k-\mu>0$, we have $|S\cap V(J)|>m+q-4$. By integrality
and \eqref{eq:smallest-cut},
\[
  m+q-3\le |S\cap V(J)|\le |S|-k+m-1.
\]
It follows that $q\le |S|-k+2$, contrary to
\eqref{eq:tutte-cut}.

We have proved that $G-D$ has a perfect matching whenever $|D|<k$
and $v-|D|$ is even. The largest integer less than $k$ with the
same parity as $v$ is $k-2$ when $v$ and $k$ are both even, and
$k-1$ when they have opposite parity. These cases exhaust all
possibilities, since $vk=2|E(G)|$ and hence $k$ is even
whenever $v$ is odd.
Taking deletion sets of these sizes gives the two factor-criticality
conclusions.

To prove the bounds on extendability and near-extendability, put
$t=\lceil k/2\rceil-1$. Suppose first that $v$ is even. Then $2t+2\le k+1<v$. Let $M$ be any
matching of size at most $t$ in $G$, including the empty matching.
Deleting its endpoints removes $2|M|\le 2t<k$ vertices and leaves
a graph of even order. By the deletion result, this graph has a
perfect matching. The union of this perfect matching with
$M$ is a perfect matching of $G$ containing $M$. Hence $\ext(G)\ge t$.

If $v$ is odd, then $k$ is even, so $t=k/2-1$ and $2t+3=k+1<v$.
Fix a vertex $u$ of $G$ and any matching $M$ of size at most $t$
in $G-u$. Deleting $u$ and the endpoints of $M$ removes
$2|M|+1\le 2t+1=k-1$ vertices and leaves a graph of even order.
By the deletion result, the remaining graph has a perfect matching.
The union of this perfect matching with
$M$ is a perfect matching of $G-u$ containing $M$.
Taking $M$ to be empty gives a near-perfect matching of $G$ with
$u$ uncovered. Thus $G$ is $t$-near-extendable.
\end{proof}

\section*{Acknowledgments}
This work was supported by the National Natural Science Foundation of China
(Grant No.~12671409).

\end{document}